\documentclass{amsart}

\usepackage[T1]{fontenc}
\usepackage{lmodern}
\usepackage{amsmath,amssymb,amsthm,mathrsfs}
\usepackage{microtype}
\usepackage[hidelinks]{hyperref}

\numberwithin{equation}{section}
\allowdisplaybreaks
\newtheorem{theorem}{Theorem}

\newtheorem{lemma}{Lemma}

\newcommand{\lr}[2]{\langle #1,#2\rangle}
\newcommand{\KN}{\mathbin{\bigcirc\mspace{-15mu}\wedge\mspace{3mu}}}

\begin{document}
	
	\title[Half-Weyl pinching and rigidity]
	{Half-Weyl pinching and rigidity of four-dimensional gradient
		$\rho$-Einstein solitons}
	\author{Samuel Belo}
	
	\address[S. Belo]{Departamento  de Matem\'atica, Universidade Federal do Cear\'a - UFC, Campus do Pici, Av. Humberto Monte, Bloco 914,
		60455-760, Fortaleza - CE, Brazil}
	\email{sanetto@alu.ufc.br}
	
	
	\begin{abstract}
		We study complete four-dimensional gradient $\rho$-Einstein shrinking solitons satisfying one of two pinching conditions on a fixed half $W^\pm$ of the Weyl tensor. The Ricci--Weyl criterion applies for $0<\rho<1/4$ under nonnegative scalar curvature and $W^\pm\not\equiv0$. The Weyl--scalar criterion applies for $1/6<\rho<1/4$ under nonnegative Ricci curvature. In both cases $W^\pm$ is parallel, equality holds in the pinching condition and the scalar curvature is constant, positive when $W^\pm\not\equiv0$. The metric is Einstein or isometric to a finite quotient of $\mathbb S^2\times\mathbb R^2$.
	\end{abstract}
	
	\maketitle
	
	\section{Introduction}\label{sec:introduction}
	
	Given an $n$-dimensional Riemannian manifold $M^n$, with $n\geq3$, endowed with a metric $g$ and a smooth function $f$, we say that the triple $(M,g,f)$ is a gradient $\rho$-Einstein soliton if
	\begin{equation}\label{rhoEinstein}
		\operatorname{Ric}+\nabla^2 f=(\rho R+\lambda)g,
	\end{equation}
	for constants $\rho, \lambda \in \mathbb{R}$, where $\operatorname{Ric}$ and $R$ denote the Ricci tensor and the scalar curvature of $g$, and $\nabla^2 f$ is the Hessian of $f$. The sign of $\lambda$ determines the type of soliton: shrinking when $\lambda>0$, steady when $\lambda=0$, and expanding when $\lambda<0$. For particular values of $\rho$, the soliton receives a specific name: it is a \textit{gradient traceless Ricci soliton} if $\rho=1/n$, a \textit{gradient Schouten soliton} if $\rho=1/(2(n-1))$, and a \textit{gradient Einstein soliton} if $\rho=1/2$.
	
	Gradient $\rho$-Einstein solitons were introduced by Catino and Mazzieri~\cite{CatinoMazzieri}. Subsequently, Catino, Mazzieri and Mongodi~\cite{CatinoMazzieriMongodi} showed that if both $g$ and the vector field $\nabla f$ are complete, the soliton gives rise to a global self-similar solution of the Ricci--Bourguignon flow for all $t$ with $1-2\lambda t>0$. The flow, originally considered by Bourguignon~\cite{bourguignon1979}, is given by
	\begin{equation}\label{FlowB}
		\frac{\partial g(t)}{\partial t}
		=-2\left(\operatorname{Ric}(g(t))-\rho R_{g(t)}\,g(t)\right).
	\end{equation}
	Setting $\rho=0$ in~\eqref{FlowB} recovers the Ricci flow, while the soliton equation reduces to the gradient Ricci soliton equation. Thus, gradient Ricci solitons provide a natural class of examples of $\rho$-Einstein solitons corresponding to $\rho=0$. Einstein manifolds give another class of examples: one takes $f$ to be constant and chooses $\lambda$ so that the soliton equation is satisfied.
	
	Further examples arise from products of Euclidean space with Einstein manifolds. The generalized cylinder construction is described in the Schouten case by Borges~\cite{borges2022} and in the $\rho$-Einstein setting by Coimbra~\cite{Coimbra2024}. Given $n\geq3$, an integer $0\leq k\leq n$, and $\rho,\lambda\in\mathbb R$ with $1-\rho k\neq0$, choose a complete $k$-dimensional Einstein manifold $(N^k,g_N)$ with scalar curvature
	\begin{equation}\label{ScalarCurvatureSchouten}
		R_N=\frac{k\lambda}{1-\rho k}.
	\end{equation}
	For $(x,p)\in\mathbb R^{n-k}\times N^k$, define
	\begin{equation}\label{PotentialFunctionSchouten}
		f(x,p)=\frac12(\rho R_N+\lambda)|x|^2,
	\end{equation}
	where $|x|^2$ is the squared Euclidean norm. Then $\mathbb R^{n-k}\times N^k$, endowed with the product metric
	\[
	g=\langle\cdot,\cdot\rangle+g_N,
	\]
	and the potential function above, satisfies the $\rho$-Einstein soliton equation. For $k=0$, with $N^0$ interpreted as a point, this is the Gaussian soliton.
	
	These product models also occur in Catino and Mazzieri's classification of complete three-dimensional gradient shrinking Schouten solitons~\cite{CatinoMazzieri}: every such soliton is isometric to a finite quotient of $\mathbb S^3$, $\mathbb S^2\times\mathbb R$, or $\mathbb R^3$. In dimension four, taking $k=2$ and $N^2$ to be a round sphere gives $\mathbb S^2\times\mathbb R^2$ for $\lambda>0$ and $0<\rho<1/4$, the non-Einstein model appearing in both results below.
	
	When the scalar curvature of a $\rho$-Einstein soliton is constant, as in the generalized cylinders above, the coefficient $\rho R+\lambda$ is constant, and the soliton equation becomes a gradient Ricci soliton equation. In dimension four, Cheng and Zhou~\cite{ChengZhou2023} completed the classification of complete noncompact gradient shrinking Ricci solitons with constant scalar curvature.
	
	The reduction above does not hold throughout the $\rho$-Einstein class, as shown by the complete three-dimensional traceless Ricci solitons with nonconstant scalar curvature constructed by Agila and Gomes~\cite{AgilaGomes2024}. Their steady and shrinking examples are given, respectively, by the warped products $\mathbb H^1\times_h\mathbb F^2$ and $\mathbb R\times_h\mathbb F^2$, where $\mathbb F^2$ is a complete Ricci-flat surface and $h$ is a smooth positive warping function.
	
	For gradient shrinking Ricci solitons, pointwise pinching criteria also provide a basis for the conditions considered here. Catino~\cite{CatinoPinched2013} classified complete gradient shrinking Ricci solitons with nonnegative Ricci curvature under a pointwise pinching condition involving the full Weyl tensor. In dimension four, the criterion of Cao, Ribeiro Jr.\ and Zhou~\cite{CaoRibeiroZhou} involves the contraction of the half-Weyl tensor with the Kulkarni--Nomizu square of the traceless Ricci tensor. Cao, Ribeiro Jr.\ and Tran~\cite{cao2022rigidity} subsequently obtained a related criterion expressed in curvature norms and proved a sharp bound for this contraction, which we use in the proof of Theorem~\ref{MainTheorem}. These results motivate our first condition for $\rho$-Einstein solitons.
	
	Curvature pinching has been used to obtain rigidity for compact gradient $\rho$-Einstein shrinkers, as in the integral results of Huang~\cite{Huang2017} involving the Yamabe invariant and the theorems of Chen~\cite{Chen2024} under additional curvature assumptions. In this paper, we address this rigidity problem for complete four-dimensional shrinkers, allowing noncompact manifolds, under either of two pointwise pinching conditions on a fixed half of the Weyl tensor.
	
	Our first theorem treats the interval $0<\rho<1/4$ under $R\geq0$, a condition that follows automatically from completeness in the shrinking Schouten case by Catino and Mazzieri~\cite{CatinoMazzieri}. At the Schouten value $\rho=1/6$, it recovers the metric classification in~\cite[Theorem~4.1.1]{BeloThesis} for $W^\pm\not\equiv0$. We write $W^\pm$ for the self-dual or anti-self-dual part of the Weyl tensor and $\mathring{\operatorname{Ric}}=\operatorname{Ric}-\frac R4g$ for the traceless Ricci tensor.
	
	\begin{theorem}\label{MainTheorem}
		Let $(M^4,g,f)$ be a complete, connected and oriented gradient $\rho$-Einstein shrinking soliton satisfying
		\[
		0<\rho<\frac14,\qquad \lambda>0,\qquad R\geq0.
		\]
		Assume, for one fixed choice of sign, that $W^\pm\not\equiv0$ and
		\begin{equation}\label{PinchingCondition}
			4(\rho R+\lambda)|W^\pm|^2-2\sqrt6\,|W^\pm|^3
			\geq\frac{\sqrt6}{3}|\mathring{\operatorname{Ric}}|^2|W^\pm|.
		\end{equation}
		Then $(M^4,g)$ is Einstein or isometric to a finite quotient of $\mathbb S^2\times\mathbb R^2$.
	\end{theorem}
	
	Cao, Ribeiro Jr.\ and Wondo~\cite{CaoRibeiroWondo2026} obtained local K\"ahler structure for complete four-dimensional gradient Ricci shrinkers under a pinching condition involving half-Weyl and scalar curvature. Their result motivates the following theorem, which gives the same metric classification as Theorem~\ref{MainTheorem} and also covers the case $W^\pm\equiv0$.
	
	\begin{theorem}\label{WeylScalarRigidity}
		Let $(M^4,g,f)$ be a complete, connected and oriented gradient $\rho$-Einstein shrinking soliton with $1/6<\rho<1/4$, $\lambda>0$ and $\operatorname{Ric}\geq0$. Suppose, for one fixed choice of sign, that
		\begin{equation}\label{WeylScalarPinching}
			\left(|W^\pm|-\frac{R}{2\sqrt6}\right)
			\left(\frac1{\sqrt6}\left(2\lambda-\frac{1-4\rho}{2}R\right)
			-|W^\pm|\right)\geq0.
		\end{equation}
		Then $(M^4,g)$ is Einstein or isometric to a finite quotient of $\mathbb S^2\times\mathbb R^2$.
	\end{theorem}
	
	In the compact case, the Einstein conclusion already follows from Catino and Mazzieri~\cite[Theorem~3.1(ii)]{CatinoMazzieri}.
	
	Equality in both pinching conditions is attained by the generalized cylinder $\mathbb S^2\times\mathbb R^2$ constructed above.
	
	\section{Preliminaries}\label{sec:preliminaries}
	
	We use $\operatorname{Ric}_f=\operatorname{Ric}+\nabla^2 f$, $\Delta=\operatorname{div}\nabla$ and $\Delta_f=\Delta-\langle\nabla f,\nabla\,\cdot\rangle$. The notation $L_f^p(M)$ refers to $L^p(M,e^{-f}\,dV_g)$.
	
	The following lemma presents some fundamental identities in the study of $\rho$-Einstein solitons; see~\cite[Section~3]{CatinoMazzieri}.
	
	\begin{lemma}\label{StructuralIdentities}
		Let $(M^4,g,f)$ be a gradient $\rho$-Einstein soliton. Then
		\begin{align}
			\Delta f&=4\lambda-(1-4\rho)R,\label{traceEquation}\\
			(1-6\rho)\nabla R&=2\operatorname{Ric}(\nabla f,\cdot),
			\label{ScalarGradient}\\
			(1-6\rho)\Delta R
			&=\langle\nabla R,\nabla f\rangle
			+2(\rho R+\lambda)R-2|\operatorname{Ric}|^2.
			\label{ScalarEquation}
		\end{align}
	\end{lemma}
	
	We use the curvature convention $R_{ijij}=K(e_i,e_j)$ for orthonormal pairs $e_i,e_j$, where $K(e_i,e_j)$ is the sectional curvature of the plane they span.
	In this work, the curvature norm is normalized by
	$$\langle S,T\rangle=\frac14S_{ijkl}T^{ijkl}$$ for algebraic curvature tensors. For two symmetric two-tensors, the Kulkarni--Nomizu product used below is
	\[
	(S\KN T)_{ijkl}
	=S_{ik}T_{jl}+S_{jl}T_{ik}-S_{il}T_{jk}-S_{jk}T_{il}.
	\]
	We retain the usual contraction norm for two-tensors.
	
	On an oriented four-dimensional Riemannian manifold, the Hodge star operator on two-forms has eigenvalues $+1$ and $-1$. The corresponding eigenbundles are the bundles of self-dual and anti-self-dual two-forms, denoted by $\Lambda^+(M^4)$ and $\Lambda^-(M^4)$, respectively. Both have three-dimensional fibers, and the bundle of two-forms decomposes orthogonally as
	\[
	\Lambda^2(M^4)=\Lambda^+(M^4)\oplus\Lambda^-(M^4).
	\]
	
	The Weyl tensor can be viewed as an operator acting on $\Lambda^2(M^4)$. Since it preserves the two eigenbundles, its action splits as
	\[
	W=W^+\oplus W^-,
	\]
	where $W^\pm:\Lambda^\pm(M^4)\longrightarrow\Lambda^\pm(M^4)$ are symmetric, trace-free endomorphisms, called the self-dual and anti-self-dual parts of $W$, respectively. 
	
	At each point, let $w_1^\pm,w_2^\pm,w_3^\pm$ denote the eigenvalues of $W^\pm$. Since these endomorphisms are trace-free, we have
	\[
	w_1^\pm+w_2^\pm+w_3^\pm=0.
	\]
	With the curvature norm fixed above, the norm and determinant of $W^\pm$ are given by
	\[
	|W^\pm|^2=\sum_{i=1}^3(w_i^\pm)^2,
	\qquad
	\det W^\pm=\prod_{i=1}^3w_i^\pm.
	\]
	
	Let $\Pi_\pm$ denote the orthogonal projections onto $\Lambda^\pm(M^4)$. For any algebraic curvature tensor $T$ viewed as an operator on $\Lambda^2(M^4)$, its diagonal blocks are
	\[
	T^\pm=\left.\Pi_\pm T\Pi_\pm\right|_{\Lambda^\pm(M^4)}.
	\]
	
	We recall Peng Wu's Weitzenb\"ock formula~\cite[Theorem~1.3]{wu2017} in the case $m=\infty$.
	
	\begin{lemma}\label{WuWeitzenbockLemma}
		Let $(M^4,g)$ be an oriented Riemannian manifold, and let $f,\psi\in C^\infty(M)$ satisfy
		\[
		\operatorname{Ric}+\nabla^2 f=\psi g.
		\]
		Then
		\begin{align*}
			\Delta_f|W^\pm|^2={}&4\psi|W^\pm|^2-36\det W^\pm
			+2|\nabla W^\pm|^2-\lr{(\nabla^2 f\KN\nabla^2 f)^\pm}{W^\pm}.
		\end{align*}
	\end{lemma}
	
	For a gradient $\rho$-Einstein soliton, taking $\psi=\rho R+\lambda$ in Lemma~\ref{WuWeitzenbockLemma} and using $\nabla^2 f=(\rho R+\lambda)g-\operatorname{Ric}$ gives
	\begin{align}\label{WeitzenbockFormula}
		\Delta_f|W^\pm|^2={}&4(\rho R+\lambda)|W^\pm|^2-36\det W^\pm
		+2|\nabla W^\pm|^2\\
		&\quad-\lr{(\mathring{\operatorname{Ric}}\KN
			\mathring{\operatorname{Ric}})^\pm}{W^\pm}.\nonumber
	\end{align}
	Indeed, the metric terms vanish on contraction with the trace-free half-Weyl tensor.
	
	We shall also use two algebraic estimates. The first is the determinant bound for symmetric, trace-free endomorphisms in dimension three. The second is the sharp estimate of Cao, Ribeiro Jr.\ and Tran that controls the contraction with the Kulkarni--Nomizu product by curvature norms. See~\cite[Eq.~(2.8) and Lemma~6]{cao2022rigidity}.
	
	\begin{lemma}\label{AlgebraicEstimatesLemma}
		Let $(M^4,g)$ be an oriented Riemannian manifold. For either choice of sign, the half-Weyl tensor satisfies
		\begin{equation}\label{AlgebraicEstimates}
			36\det W^\pm\leq2\sqrt6\,|W^\pm|^3,\qquad
			\lr{(\mathring{\operatorname{Ric}}\KN
				\mathring{\operatorname{Ric}})^\pm}{W^\pm}
			\leq\frac{\sqrt6}{3}|\mathring{\operatorname{Ric}}|^2|W^\pm|.
		\end{equation}
	\end{lemma}
	
	On a complete manifold, we take smooth cut-offs $0\leq\eta_r\leq1$, equal to one on $B_r(p_0)$ and supported in $B_{2r}(p_0)$, with $|\nabla\eta_r|\leq c/r$, where $p_0\in M$ is fixed and $c>0$ is independent of $r$.
	
	\section{Proof of Main Results}\label{sec:proofs}

	\begin{proof}[\textbf{Proof of Theorem~\ref{MainTheorem}}]
		Fix the sign in~\eqref{PinchingCondition} and write $u=|W^\pm|$. The function $u$ is locally Lipschitz, $u^2$ is smooth, and Kato's inequality gives $|\nabla u|\leq|\nabla W^\pm|$. Combining the Weitzenb\"ock formula~\eqref{WeitzenbockFormula} with~\eqref{AlgebraicEstimates} and the pinching condition~\eqref{PinchingCondition}, we obtain
		\begin{align*}
			\Delta_f u^2
			&\geq 2|\nabla W^\pm|^2+4(\rho R+\lambda)u^2
			-2\sqrt6\,u^3-\frac{\sqrt6}{3}|\mathring{\operatorname{Ric}}|^2u\\
			&\geq 2|\nabla W^\pm|^2\geq 2|\nabla u|^2 .
		\end{align*}
		For every $\varphi\in C_c^\infty(M)$, expanding $|\nabla(\varphi u)|^2$ and integrating by parts gives
		\begin{align}\label{OriginalCutoffEstimate}
			&\int_M|\nabla(\varphi u)|^2 e^{-f}\,dV_g
			-\int_M u^2|\nabla\varphi|^2 e^{-f}\,dV_g\nonumber\\
			&\qquad=\int_M\varphi^2\left(|\nabla u|^2-\tfrac12\Delta_f u^2\right)e^{-f}\,dV_g
			\leq0 .
		\end{align}
		
		Since $\operatorname{Ric}_f=(\rho R+\lambda)g\geq\lambda g$, \cite[Corollary~5.1]{WeiWylie2009} gives
		\begin{equation}\label{FiniteWeightedVolume}
			\operatorname{Vol}_f(M)=\int_M e^{-f}\,dV_g<\infty .
		\end{equation}
		Multiplying~\eqref{traceEquation} by $\varphi^2u^2e^{-f}$ and integrating by parts, we obtain
		\begin{align*}
			&\int_M \bigl((1-4\rho)R-4\lambda\bigr)\varphi^2u^2 e^{-f}\,dV_g
			=-\int_M \varphi^2 u^2(\Delta f)\,e^{-f}\,dV_g\\
			&\qquad=\int_M\bigl(2\varphi u\lr{\nabla(\varphi u)}{\nabla f}-\varphi^2 u^2|\nabla f|^2\bigr)e^{-f}\,dV_g\\
			&\qquad=\int_M\left(|\nabla(\varphi u)|^2
			-|\nabla(\varphi u)-\varphi u\nabla f|^2\right)e^{-f}\,dV_g\\
			&\qquad\leq\int_M u^2|\nabla\varphi|^2e^{-f}\,dV_g ,
		\end{align*}
		where the last inequality follows from~\eqref{OriginalCutoffEstimate}. Since $\rho R+\lambda>0$, the pinching condition gives $\frac{\sqrt6}{2}u\leq\rho R+\lambda$. Setting $\kappa=\frac{\sqrt6}{2}(1-4\rho)>0$, we have $\kappa u-\lambda\leq\rho\bigl((1-4\rho)R-4\lambda\bigr)$, and hence
		\begin{equation}\label{OptimizedCubicEstimate}
			\kappa\int_M\varphi^2u^3 e^{-f}\,dV_g
			\leq \lambda\int_M\varphi^2u^2 e^{-f}\,dV_g
			+\rho\int_Mu^2|\nabla\varphi|^2 e^{-f}\,dV_g .
		\end{equation}
		
		Take $\varphi=\eta_r^3$ and set $z_r=\eta_r^2u$. Since $\varphi^2u^2\leq z_r^2$ and the cut-off bound $|\nabla\eta_r|\leq c/r$ gives $u^2|\nabla\varphi|^2\leq (9c^2/r^2)z_r^2$, \eqref{OptimizedCubicEstimate} yields
		\[
		\kappa\int_M z_r^3 e^{-f}\,dV_g
		\leq\left(\lambda+\frac{9\rho c^2}{r^2}\right)
		\int_M z_r^2 e^{-f}\,dV_g .
		\]
		By H\"older's inequality,
		\[
		\left(\int_M z_r^2 e^{-f}\,dV_g\right)^{3/2}
		\leq \operatorname{Vol}_f(M)^{1/2}\int_M z_r^3 e^{-f}\,dV_g .
		\]
		Since $z_r$ has compact support, these inequalities yield
		\[
		\int_M z_r^2 e^{-f}\,dV_g
		\leq \frac{\operatorname{Vol}_f(M)}{\kappa^2}\left(\lambda+\frac{9\rho c^2}{r^2}\right)^2,
		\]
		which is uniformly bounded for $r\geq 1$. Applying~\eqref{OriginalCutoffEstimate} with the same $\varphi=\eta_r^3$ gives
		\[
		\int_{B_r(p_0)}|\nabla u|^2e^{-f}\,dV_g
		\leq \frac{9c^2}{r^2}\int_M z_r^2e^{-f}\,dV_g
		\longrightarrow0 .
		\]
		Since $M$ is connected, it follows that $u$ is constant. This constant is positive because $W^\pm\not\equiv0$.
		
		With $\Delta_f u^2=0$, the initial inequalities force $\nabla W^\pm=0$ and equality in~\eqref{AlgebraicEstimates} and~\eqref{PinchingCondition}. In particular, equality in the determinant estimate~\cite[Eq.~(2.8)]{cao2022rigidity} gives the spectrum $\{2s,-s,-s\}$ with $s=u/\sqrt6>0$.
		
		After reversing the orientation if necessary, the chosen half is $W^+$. Since $W^+$ is parallel, its divergence vanishes ($\delta W^+=0$). Since $W^+$ also has two distinct eigenvalues, we can apply
		\cite[Proposition~5(i)]{Derdzinski1983} to conclude that
		$(24u^2)^{1/3}g$ is locally K\"ahler. As $u$ is constant, $g$ itself is locally K\"ahler and satisfies $R^2=24u^2$ by~\cite[Proposition~2(ii)]{Derdzinski1983}. Together with $R\geq0$, this gives $R=2\sqrt6\,u>0$.
		
		Thus $\mu=\rho R+\lambda$ is a positive constant and $\operatorname{Ric}+\nabla^2 f=\mu g$. Since $\delta W^+=0$, \cite[Theorem~1.1]{Wu2014Gradient} implies that $(M^4,g)$ is Einstein or isometric to a finite quotient of $\mathbb S^2\times\mathbb R^2$, as the other models $\mathbb S^3\times\mathbb R$ and $\mathbb R^4$ are locally conformally flat and have $W^\pm=0$.
	\end{proof}
	
	\begin{proof}[\textbf{Proof of Theorem~\ref{WeylScalarRigidity}}]
		Fix the sign in~\eqref{WeylScalarPinching} and write $u=|W^\pm|$. Since $\operatorname{Ric}\geq0$, we have $R\geq0$ and $\operatorname{Ric}_f=(\rho R+\lambda)g\geq\lambda g$. By~\cite[Corollary~5.1]{WeiWylie2009}, $\int_M e^{-f}\,dV_g<\infty$. Also, \eqref{ScalarGradient} gives
		\[
		\lr{\nabla R}{\nabla f}
		=\frac{2}{1-6\rho}\operatorname{Ric}(\nabla f,\nabla f)\leq0.
		\]
		
		For $p=1,2$, multiply~\eqref{traceEquation} by $\eta_r^2R^{p-1}e^{-f}$ and integrate by parts to obtain
		\begin{align*}
			&(1-4\rho)\int_M\eta_r^2R^p e^{-f}\,dV_g
			+\int_M\eta_r^2R^{p-1}|\nabla f|^2e^{-f}\,dV_g\\
			&\quad=4\lambda\int_M\eta_r^2R^{p-1}e^{-f}\,dV_g
			+2\int_M\eta_rR^{p-1}\lr{\nabla\eta_r}{\nabla f}e^{-f}\,dV_g\\
			&\qquad+\int_M\eta_r^2\lr{\nabla(R^{p-1})}{\nabla f}e^{-f}\,dV_g.
		\end{align*}
		Since $\lr{\nabla(R^{p-1})}{\nabla f}\leq0$, we drop the last term and apply Young's inequality to the term involving $\nabla\eta_r$ to obtain
		\begin{align*}
			&(1-4\rho)\int_M\eta_r^2R^p e^{-f}\,dV_g
			+\frac12\int_M\eta_r^2R^{p-1}|\nabla f|^2e^{-f}\,dV_g\\
			&\quad\leq
			4\lambda\int_M\eta_r^2R^{p-1}e^{-f}\,dV_g
			+2\int_MR^{p-1}|\nabla\eta_r|^2e^{-f}\,dV_g.
		\end{align*}
		Dropping the nonnegative term involving $|\nabla f|^2$ on the left and using the bounds for $\eta_r$, we obtain
		\[
		(1-4\rho)\int_{B_r(p_0)}R^p e^{-f}\,dV_g
		\leq\left(4\lambda+\frac{2c^2}{r^2}\right)
		\int_MR^{p-1}e^{-f}\,dV_g.
		\]
		Applying this successively for $p=1,2$ and letting $r\to\infty$ gives $R\in L_f^2(M)$. By~\eqref{WeylScalarPinching}, $u$ lies between the two roots of the pinching product as a polynomial in $u$. Since $R\geq0$ and $1-4\rho>0$, we have
		\[
		0\leq u\leq\max\left\{\frac R{2\sqrt6},\frac{2\lambda}{\sqrt6}\right\}
		\leq\frac{R+4\lambda}{2\sqrt6},
		\]
		so $u\in L_f^2(M)$.
		
		Let $P$ denote the product in~\eqref{WeylScalarPinching}. Expanding $P$ and using $|\operatorname{Ric}|^2=|\mathring{\operatorname{Ric}}|^2+R^2/4$ gives
		\begin{align}\label{PinchingIdentity}
			2(\rho R+\lambda)u-\sqrt6\,u^2-\frac1{\sqrt6}|\mathring{\operatorname{Ric}}|^2
			&=\sqrt6\,P-\frac{|\operatorname{Ric}|^2-(\rho R+\lambda)R}{\sqrt6}.
		\end{align}
		Equation~\eqref{ScalarEquation} can be written as
		\begin{equation}\label{DriftedScalar}
			2\bigl(|\operatorname{Ric}|^2-(\rho R+\lambda)R\bigr)
			=(6\rho-1)\Delta_f R+6\rho\lr{\nabla R}{\nabla f}.
		\end{equation}
		
		For $\varepsilon>0$, set $u_\varepsilon=(u^2+\varepsilon^2)^{1/2}$. The chain rule and Cauchy--Schwarz give $|\nabla u_\varepsilon| \leq |\nabla W^\pm|$. Using~\eqref{WeitzenbockFormula} and~\eqref{AlgebraicEstimates}, we obtain
		\begin{align*}
			\Delta_f u_\varepsilon
			&=\frac{\Delta_f(u^2)-2|\nabla u_\varepsilon|^2}{2u_\varepsilon}\\
			&\geq 2(\rho R+\lambda)\frac{u^2}{u_\varepsilon}
			-\sqrt6\,\frac{u^3}{u_\varepsilon}
			-\frac1{\sqrt6}|\mathring{\operatorname{Ric}}|^2.
		\end{align*}
		Since $u^2/u_\varepsilon = u_\varepsilon - \varepsilon^2/u_\varepsilon \geq u - \varepsilon$ and $u^3/u_\varepsilon\leq u^2$, combining~\eqref{PinchingIdentity} and~\eqref{DriftedScalar} gives
		\[
		\Delta_f v_\varepsilon
		\geq \sqrt6\,P-\frac{3\rho}{\sqrt6}\lr{\nabla R}{\nabla f}
		-2\varepsilon(\rho R+\lambda),
		\qquad
		v_\varepsilon=u_\varepsilon+\frac{6\rho-1}{2\sqrt6}R.
		\]
		
		Since $v_\varepsilon>0$, we multiply the inequality by $\eta_r^2v_\varepsilon$ and integrate with respect to $e^{-f}\,dV_g$. Weighted integration by parts gives
		\begin{align*}
			&\int_M\eta_r^2v_\varepsilon
			\left(\sqrt6\,P-\frac{3\rho}{\sqrt6}\lr{\nabla R}{\nabla f}
			-2\varepsilon(\rho R+\lambda)\right)e^{-f}\,dV_g\\
			&\quad\leq\int_M\eta_r^2v_\varepsilon\Delta_f v_\varepsilon e^{-f}\,dV_g\\
			&\quad=-\int_M\lr{\nabla(\eta_r^2v_\varepsilon)}{\nabla v_\varepsilon}e^{-f}\,dV_g.
		\end{align*}
		Using $\lr{\nabla(\eta_r^2 v_\varepsilon)}{\nabla v_\varepsilon} = |\nabla(\eta_r v_\varepsilon)|^2 - v_\varepsilon^2|\nabla\eta_r|^2$, we obtain
		\begin{align*}
			&\int_M|\nabla(\eta_r v_\varepsilon)|^2e^{-f}\,dV_g
			+\int_M\eta_r^2v_\varepsilon
			\left(\sqrt6\,P-\frac{3\rho}{\sqrt6}\lr{\nabla R}{\nabla f}\right)e^{-f}\,dV_g\\
			&\quad\leq
			\int_Mv_\varepsilon^2|\nabla\eta_r|^2e^{-f}\,dV_g
			+2\varepsilon\int_M\eta_r^2v_\varepsilon(\rho R+\lambda)e^{-f}\,dV_g .
		\end{align*}
		For fixed $r$, let $\varepsilon\to0$. On the compact support of $\eta_r$, $u_\varepsilon\to u$ and $\nabla u_\varepsilon\to\nabla u$ almost everywhere, with $|\nabla u_\varepsilon|\leq|\nabla W^\pm|$. Writing $v=u+\frac{6\rho-1}{2\sqrt6}R$, dominated convergence and $|\nabla\eta_r|\leq c/r$ yield
		\begin{align*}
			&\int_M|\nabla(\eta_r v)|^2e^{-f}\,dV_g
			+\int_M\eta_r^2v
			\left(\sqrt6\,P-\frac{3\rho}{\sqrt6}\lr{\nabla R}{\nabla f}\right)e^{-f}\,dV_g\\
			&\quad\leq\frac{c^2}{r^2}\int_Mv^2e^{-f}\,dV_g.
		\end{align*}
		Both terms on the left are nonnegative, and the right-hand side tends to zero since $v\in L_f^2(M)$. As $\eta_r=1$ on $B_r(p_0)$ and $M$ is connected, it follows that $v$ is constant and $vP=v\lr{\nabla R}{\nabla f}=0$. If $v=0$, then $u=R=0$. In either case,
		\[
		P=0,\qquad \lr{\nabla R}{\nabla f}=0.
		\]
		By~\eqref{ScalarGradient} and $\operatorname{Ric}\geq0$, we have $\operatorname{Ric}(\nabla f,\cdot)=0$ and hence $\nabla R=0$. Equation~\eqref{ScalarEquation} then gives $|\operatorname{Ric}|^2=(\rho R+\lambda)R$.
		
		If $u\not\equiv0$, multiplying~\eqref{PinchingIdentity} by $2u$ gives equality in~\eqref{PinchingCondition}, and the conclusion follows from Theorem~\ref{MainTheorem}. If $u\equiv0$, the identity $P=0$ gives $R=0$ or $\rho R+\lambda=R/4$. In either case $|\operatorname{Ric}|^2=R^2/4$, and $(M^4,g)$ is Einstein.
	\end{proof}

	
		
	
\end{document}